\documentclass[11pt]{amsart}
\usepackage[margin=1in]{geometry}
\usepackage{lmodern}
\usepackage{amsmath,amssymb,amsthm,microtype, amsaddr}
\usepackage[hidelinks]{hyperref}
\newtheorem{theorem}{Theorem}[section]
\newtheorem{lemma}[theorem]{Lemma}
\newtheorem{proposition}[theorem]{Proposition}
\newtheorem{corollary}[theorem]{Corollary}
\hypersetup{pdftitle={8-connectivity of contraction-critical graphs},
pdfkeywords={contraction-critical graph, connectivity, graph minor, Kempe change}}
\title{8-connectivity of contraction-critical graphs}

\author{Gexin Yu}
\address{Department of Mathematics, William \& Mary, Williamsburg, VA, 23185, USA. }
\email{gyu@wm.edu}
\date{}

\begin{document}
\maketitle
\begin{abstract}
A graph is $k$-contraction-critical if it is $k$-chromatic and every
proper minor is $(k-1)$-colorable. We prove that every noncomplete
$k$-contraction-critical graph with $k\ge8$ is $8$-connected.
Mader's separator theorems reduce the proof to five types of color
partitions of a separator of order 7. We construct rooted minors whose
boundary color partitions extend to the corresponding side of the
separation. The main case reduces to a 6-root theorem proved using
Kempe paths, rooted triangles, and the merger of at most one pair of
roots. We include self-contained proofs of the small routing results
used in the argument.
\end{abstract}

\section{Introduction}\label{sec:introduction}

A graph $G$ is \emph{$k$-contraction-critical} if $\chi(G)=k$ and every
proper minor of $G$ is $(k-1)$-colorable. These graphs arise naturally
from Hadwiger's Conjecture~\cite{Hadwiger}, which asserts that every
$k$-chromatic graph has a $K_k$ minor: equivalently, $K_k$ is the only
$k$-contraction-critical graph. The conjecture holds for $k\le6$;
the cases $k=5$ and $k=6$ are equivalent to the Four Color Theorem by results
of Wagner~\cite{Wagner} and Robertson, Seymour, and Thomas~\cite{RST}.
Recent work includes linear bounds relating chromatic number to
Hadwiger number~\cite{NS,WoodLinear}, a linear list-coloring
bound~\cite{GX}, and reported counterexamples to the Odd Hadwiger Conjecture~\cite{KSSW} and to Hadwiger's Conjecture~\cite{OAICounterexample}.
The connectivity forced by contraction-criticality is a structural
question in its own right.

Dirac~\cite{Dirac} proved that every noncomplete
$k$-contraction-critical graph with $k\ge5$ is $5$-connected.
Mader~\cite{Mader} proved $6$-connectivity for the noncomplete
$6$-contraction-critical case and the following two results; see also
\cite[Theorems~1.1 and~1.5]{LLRY}.

\begin{theorem}[Mader~\cite{Mader}]\label{ext:connectivity}
Every noncomplete $k$-contraction-critical graph with $k\ge7$ is
$7$-connected.
\end{theorem}

\begin{theorem}[Mader~\cite{Mader}]\label{ext:separator}
Let $G$ be $k$-contraction-critical. If $S\subseteq V(G)$ satisfies
$|S|\le k-1$ and $\alpha(G[S])\ge |S|-3$, then $G-S$ is connected.
\end{theorem}

For general $k$, Kawarabayashi~\cite{Kaw} obtained the connectivity
bound $\lceil2k/27\rceil$. Kawarabayashi and Yu~\cite{KY13} reported
$\lceil k/9\rceil$, and Liu, Rolek, and Yu~\cite{LRY} stated the
improvement $\lceil k/8\rceil$. The revision~\cite{KY26} gives a
corrected proof of the latter bound. For fixed connectivity targets,
Lafferty, Liu, Rolek, and Yu~\cite{LLRY} prove $8$-connectivity for
$k\ge17$, $9$-connectivity for $k\ge29$, and $10$-connectivity for
$k\ge41$. Related work of Rolek, Song, and Thomas~\cite{RST8} shows
that an $8$-contraction-critical graph with no $K_7$ minor has at most
one vertex of degree 8.

The guiding conjecture asks whether every noncomplete
$k$-contraction-critical graph is $k$-connected; see~\cite{LLRY}.
We prove its case $k=8$, and 8-connectivity for all larger $k$.

\begin{theorem}\label{main:thm:main}
Let $k\ge8$. Every noncomplete $k$-contraction-critical graph is
$8$-connected. In particular, every noncomplete $8$-contraction-critical
graph is $8$-connected.
\end{theorem}

The complete graph must be excluded, since $K_8$ has connectivity 7.

\emph{Proof strategy.}
Suppose that a separator $S$ of order 7 divides $G$ into two sides.
We contract disjoint connected sets on one side and color the resulting
proper minor. To combine this coloring with one of the original side,
we must realize the same partition of $S$ into color classes.
A rooted minor is \emph{faithful} if every color partition it allows can be realized before contraction.

Mader's theorems reduce the boundary coloring to five types. Of these, three follow from a common gluing argument; the other two are
$(2,2,1,1,1)$ and $(3,2,1,1)$. The first uses small rooted minors
from Kempe paths. The second reduces to six roots, one representing
two boundary vertices. Pairwise Kempe connections do not control all
color partitions: a triple can fail to admit a monochromatic
recoloring even when no pair is Kempe-connected. Our 6-root theorem
handles these triples by rooted triangles and, when needed, merging
one independent pair of roots.

Section~\ref{sec:outline} gives the reduction and proves the main
theorem assuming the two remaining cases. Section~\ref{sec:routing}
develops the rooted-minor tools, and Sections~\ref{sec:alpha2}
and~\ref{sec:palettes} treat those cases. Appendix~\ref{app:routing} proves
the routing results of Kriesell and Mohr~\cite{KM} used here, and
Appendix~\ref{app:six} proves the 6-root theorem.

\section{The separator reduction}\label{sec:outline}

\subsection{Graphs and colorings}

All graphs are finite and simple. Write $G[X]$ for the subgraph
induced by $X\subseteq V(G)$ and $G-X=G[V(G)- X]$.
Disjoint vertex sets are \emph{anticomplete} if no edge joins them.
A \emph{separation} $(G_1,G_2)$ of $G$ consists of induced subgraphs
with $G=G_1\cup G_2$ and both $V(G_i)- S$ nonempty, where
$S=V(G_1)\cap V(G_2)$ is the \emph{separator} or \emph{boundary}.
A minor of $G$ is \emph{proper} if it is not isomorphic to $G$.

A proper $r$-coloring uses at most $r$ colors. A vertex set is
\emph{rainbow} if its colors are distinct and \emph{monochromatic}
if it has one color. Write $\varphi(X)$ for the set of colors on $X$. The \emph{color
partition} on $X$, denoted $\pi_\varphi(X)$, is the partition of $X$
into the nonempty color classes of $\varphi$. Write
\[
 F_\varphi[C]=F[\varphi^{-1}(C)]
\]
for the subgraph of $F$ induced by the vertices whose colors lie in a
set $C$. A partition of $X$ is \emph{realized} by $\varphi$ if it
equals $\pi_\varphi(X)$. An \emph{$(i,j)$-component}, or \emph{Kempe
chain}, is a component of $F_\varphi[\{i,j\}]$. Interchanging $i$ and
$j$ on it is a \emph{Kempe change}; a change \emph{at} $x$ uses the
component containing $x$. Vertices $x$ and $y$ of distinct colors are
\emph{Kempe-connected} if they lie in one
$(\varphi(x),\varphi(y))$-component; a path between them in this
component is a \emph{Kempe path}. Recolorings that change only
vertices of colors in a set $C$, using only colors of $C$, and that
depend only on $F_\varphi[C]$, commute when their sets $C$ are
disjoint. On a separator $S$, a color class of $\varphi$ is a
\emph{boundary class}; it is \emph{large} if it has at least two
vertices, and a color absent from $S$ is \emph{auxiliary}.

\subsection{Roots and models}

A \emph{root} is a distinguished vertex. A root obtained by contracting
a set containing several vertices of a separator \emph{represents}
those vertices, and its \emph{weight} is their number; other roots
have weight 1. A partition of the roots is \emph{realizable} with $r$
colors if some proper $r$-coloring realizes it. Thus the realizable
partitions describe exactly which colorings of the roots extend, up to
a permutation of colors; see~\cite{DS}.

A \emph{model} is a family $\mathcal B$ of pairwise disjoint connected
vertex sets such that every root lies in one of them and each of them
contains a root; its members are the \emph{branch sets}. Usually each contains
exactly one root; roots in a common branch set are \emph{merged}, and
merged roots will always be pairwise nonadjacent. The \emph{rooted
minor} $M_{\mathcal B}$ is obtained by contracting the branch sets and
deleting all other vertices; two branch sets are adjacent in it if an
edge joins them. A model \emph{represents} a pair $xy$ of roots if
their branch sets are distinct and adjacent, and \emph{realizes} a
graph $\Gamma$ on the roots if it represents every edge of $\Gamma$.
With one root in each branch set, it is a \emph{rooted
$\Gamma$-minor}. A rooted $K_3$ minor is a \emph{rooted triangle}.
A proper coloring of $M_{\mathcal B}$ induces a partition of the
roots, by giving each root the color of its branch set; the model
\emph{permits} the partitions induced in this way. The model is
\emph{$r$-faithful} in $F$ if every partition it permits with at most
$r$ colors is realizable in $F$ with $r$ colors. A model in a graph obtained from $F$
by contracting connected sets \emph{lifts} to $F$ by expanding each
contracted vertex in its branch set. For a positive weight function
$\omega$ on the vertices of a graph $L$, write $\alpha_\omega(L)$ for
the maximum weight of an independent set of $L$.

\subsection{Gluing}

Let $(G_1,G_2)$ be a separation with separator $S$. Colorings
$\varphi_i$ of $G_i$ \emph{glue} if
$\pi_{\varphi_1}(S)=\pi_{\varphi_2}(S)$: a permutation of colors then
makes them agree on $S$, and together they form a proper coloring of
$G$.

\begin{lemma}[Gluing criterion]\label{lem:gluing}
Let $(G_1,G_2)$ be a separation of a $k$-contraction-critical graph $G$
with separator $S$, put $r=k-1$, and let $\varphi$ be a proper
$r$-coloring of $G_1$. Let $F$ be the subgraph of $G_1$ induced by the
vertices of $m$ colors of $\varphi$, where $|S|\le m\le r$ and
$S\subseteq V(F)$. If $F$ has an $m$-faithful model with root set $S$,
then $G$ is $r$-colorable.
\end{lemma}
\begin{proof}
Contract the branch sets, delete the other vertices of $G_1-S$, and
retain $G_2$. Every vertex of the nonempty set $V(G_1)- S$ is
deleted or contracted together with a vertex of $S$, so the result is
a proper minor of $G$ and has a proper $r$-coloring $\gamma$. Give each
vertex of $S$ the color of its branch set. This colors $G_2$
properly, since merged vertices of $S$ are nonadjacent and every other
edge of $G_2$ survives in the minor. Since $G_1$ is an induced subgraph of $G$, the contracted vertices induce
$M_{\mathcal B}$, which has at most $|S|\le m$ vertices. By
faithfulness, the partition $\pi_\gamma(S)$ is realized by a proper
coloring $\psi$ of $F$ with the $m$ colors of $F$. Extended by
$\varphi$ outside $F$, where only the other colors occur, $\psi$ is a
proper $r$-coloring of $G_1$ that glues with the coloring of $G_2$.
\end{proof}

\subsection{The five boundary types}

\begin{lemma}[Extremal boundary coloring]\label{setup:lem:setting}
Let $k\ge8$ and $r=k-1$. If a noncomplete $k$-contraction-critical
graph $G$ is not $8$-connected, then it has a separation $(G_1,G_2)$
with $|S|=7$ and $\alpha(G[S])\in\{2,3\}$.
Choose a maximum independent set $U$ of $G[S]$ and put
$W=S- U$. After exchanging the sides if necessary, $G_1$
has a proper $r$-coloring $\varphi$ such that:
\begin{enumerate}
\item $U$ is a boundary class;
\item subject to~1, the number $p$ of colors on $W$ is maximum,
and $p<|W|$;
\item each large boundary class in $W$, of color $c$ say, lies in one
$(c,f)$-component for every auxiliary color $f$.
\end{enumerate}
\end{lemma}
\begin{proof}
A noncomplete $k$-chromatic graph has more than $k\ge8$ vertices, so
$G$ has a separating set of order at most 7; by
Theorem~\ref{ext:connectivity} it has one, $S$, of order exactly 7,
and every component of $G-S$ has neighborhood $S$. Split these
components into two nonempty sides. Proper subgraphs of $G$ are
$r$-colorable; if $S$ were a clique, proper $r$-colorings of the two sides
would be rainbow on $S$ and would glue. Theorem~\ref{ext:separator},
with $|S|=7\le k-1$, excludes $\alpha(G[S])\ge4$. Thus
$\alpha(G[S])\in\{2,3\}$.

The set $U\cup(V(G_2)- S)$ is connected, because every
component of $G_2-S$ is adjacent to all of $S$. Contracting it gives a
proper minor in which the contracted vertex is adjacent to all of $W$;
a proper $r$-coloring of this minor gives a proper $r$-coloring of $G_1$ with
property~1. The same holds with the sides exchanged. If both sides had such colorings that are rainbow on $W$, then these colorings would glue. Choose a side
where this fails, and maximize $p$. If a large class of color $c$ met two $(c,f)$-components, then a Kempe change on one of them would increase $p$
and keep property~1, since the color of $U$ is neither $c$ nor $f$.
This argument proves property~3.
\end{proof}

Put $u=|U|$, and let $V_1,\ldots,V_p$ be the boundary classes on $W$.
The \emph{type} of the boundary coloring is the list of the sizes of
all boundary classes, including $U$.

\begin{lemma}[Pairwise adjacent boundary classes]\label{pure:lem:glue}
In Lemma~\ref{setup:lem:setting}, if an edge joins every two classes
on $W$, then $G$ is $(k-1)$-colorable.
\end{lemma}
\begin{proof}
Let $a$ be the color of $U$, let $a_i$ be the color of $V_i$, and let
$q\ge1$ be the number of large classes. Since each large class has at
least two vertices, $u+p+q\le7\le r$, so we can give the large classes
distinct auxiliary colors $b_i$, their \emph{private colors}. For a
large class let $T_i$ be the $(a_i,b_i)$-component containing it,
given by property~3; for a class of size 1 let $T_i=V_i$. The $T_i$ use
disjoint sets of colors, so they are disjoint; they meet $S$ exactly
in their classes, avoid color $a$, and are pairwise adjacent. Put
$\Pi=\{a_1,\ldots,a_p\}\cup\{b_i:|V_i|\ge2\}$.

Contract the $T_i$ and every component $K$ of $G_1-\bigcup_iT_i$
meeting $U$, delete the other vertices of $G_1-S$, and retain $G_2$.
As in the proof of Lemma~\ref{lem:gluing}, this is a proper minor; let $\gamma$ be a proper $r$-coloring of it. There are at most $u$ components
$K$, and $r-|\Pi|\ge u$. Rename the colors so that the distinct colors
$\gamma(T_i)$ lie in $\Pi$, and every other color used by a component
$K$ lies outside $\Pi$.

Permute the colors of $\Pi$ in $\varphi$ so that $V_i$ receives
$\gamma(T_i)$. The private colors then go to colors of $\Pi$ different
from all $\gamma(T_j)$, so among the sets $T_j$ the color $\gamma(T_i)$
occurs only on $T_i$. On each component $K$, interchange $a$ and
$\gamma(K)$ on all of $K$. These interchanges keep the coloring proper: every edge
leaving $K$ ends in some $T_i$; color $a$ occurs on no $T_i$; and
$\gamma(K)$ occurs on no $T_i$ or only on the unique $T_i$ with
$\gamma(T_i)=\gamma(K)$, which is not adjacent to $K$. The resulting
coloring agrees with $\gamma$ on $S$ and glues with the coloring of
$G_2$.
\end{proof}

Every class on $W$ has size at most $u$, and $p<7-u$. Thus the
possible types are those in the table.
\[
\begin{array}{c|c|c|c|l}
u&p&\text{sizes on }W&\text{type}&\text{result used}\\ \hline
2&3&(2,2,1)&(2,2,2,1)&\text{Lemma~\ref{pure:lem:glue}}\\
3&2&(3,1)\text{ or }(2,2)&(3,3,1)\text{ or }(3,2,2)&
\text{Lemma~\ref{pure:lem:glue}}\\
2&4&(2,1,1,1)&(2,2,1,1,1)&\text{Lemma~\ref{alpha:lem:type}}\\
3&3&(2,1,1)&(3,2,1,1)&\text{Theorem~\ref{split:thm:p3}}
\end{array}
\]

\begin{proof}[Proof of Theorem~\ref{main:thm:main}]
Suppose that the theorem fails for some $k\ge8$, put $r=k-1$, and take the
setting of Lemma~\ref{setup:lem:setting}. In the first two rows of the
table, the union of any two classes on $W$ has more than $u$ vertices, so
an edge joins them, and Lemma~\ref{pure:lem:glue} gives a
contradiction.

In the last two rows, let $F$ be the subgraph of $G_1$ induced by the
vertices of the $p+1$ colors on $S$ and of $6-p$ auxiliary colors, seven
colors in all. Rename them so that $U$ has color $7$, the unique large
class $P$ on $W$ has color $1$, and the classes of size 1 have colors
$2,3,4$ in the third row and $2,3$ in the fourth. Now $F[S]=G[S]$, and each Kempe chain of $G_1$ on two colors of $F$ is a
Kempe chain of $F$; so by property~3, $P$ lies in one
$(1,f)$-component of $F$ for every color $f$ of $F$ absent from $S$.
Lemma~\ref{alpha:lem:type} in the third row and
Theorem~\ref{split:thm:p3} in the fourth give a $7$-faithful model in
$F$ with root set $S$, and Lemma~\ref{lem:gluing} gives a contradiction.
\end{proof}

\emph{What remains.}
The last two types differ from the first two because some boundary
classes can be nonadjacent. A coloring of a contracted graph may
identify them, so the construction must control which identifications
are possible. For two boundary vertices of distinct colors, a Kempe change realizes
the identification unless they are Kempe-connected. We therefore
require adjacent branch sets for such pairs. The
$(3,2,1,1)$ case also requires control of monochromatic triples;
this is the purpose of the 6-root theorem.

\section{Rooted minors from Kempe chains}\label{sec:routing}

Unless stated otherwise, $\varphi$ denotes the coloring under
discussion.

\subsection{Routing Kempe paths}

For a proper coloring $\varphi$ of a graph $F$ and a set $T$ of rainbow
roots, the \emph{Kempe graph} $K_\varphi(F,T)$ is the graph on $T$ whose
edges are the Kempe-connected pairs. Following Kriesell and
Mohr~\cite{KM}, a graph $D$ has \emph{property~$(\ast)$} if for every
such $F,\varphi,T$ and every identification of $V(D)$ with $T$ under
which $D\subseteq K_\varphi(F,T)$, the graph $F$ has a rooted
$D$-minor. The edges of $D$ are \emph{demands}, and finding the rooted
$D$-minor is \emph{routing} $D$. Kempe paths between roots use only
colors of roots, so it suffices to work in $F_\varphi[\varphi(T)]$, in
which $T$ contains exactly one vertex of each color, as in~\cite{KM}. We
use the following two results; for completeness, they are proved in
Appendix~\ref{app:routing}.

\begin{theorem}[Kriesell--Mohr~\cite{KM}]\label{route:cor:unicyclic}
Every graph in which each component has at most one cycle has
property~$(\ast)$.
\end{theorem}

\begin{theorem}[Kriesell--Mohr~\cite{KM}]\label{route:thm:trianglefree}
Every triangle-free graph on at most five vertices has property~$(\ast)$.
\end{theorem}

\subsection{Controlling the colors of branch sets}

The following refinements keep simultaneous constructions disjoint.

\begin{lemma}[Routing three roots]\label{lem:three-routing}
Let $t,p,q$ be rainbow roots and let $D_0$ be a graph on them whose
edges have Kempe paths. There is a model realizing $D_0$ in which
the branch sets at $p$ and $q$ use only their two colors, and that at $t$
uses only the three root colors.
\end{lemma}
\begin{proof}
If $pq\notin E(D_0)$, keep $p$ and $q$ as singleton branch sets and assign
to $t$ the union of $\{t\}$ and its required Kempe paths, with their
other ends removed.

Otherwise fix a Kempe $p,q$-path $R$. From $t$, follow a Kempe path
to each of its $D_0$-neighbors $s$ up to its first contact $c_s$ with
$R$. The contact has color $\varphi(s)$. These prefixes, with the
contacts deleted, together with $t$ form its branch set. Split $R$
into adjacent branch sets containing $p$ and $q$. With two contacts,
split between them; then $t$ sees both branch sets, regardless of
their order. With one contact $c_s$, split so that it belongs to the
branch set of $s$, which is possible since $c_s$ is not the other
end of $R$. With no contact, any split works.
\end{proof}

\begin{lemma}[Spokes with distinct centers]\label{ab:lem:matching}
Let $T\cup X$ be rainbow roots, where $T\cap X=\varnothing$ and
$|T|\ge2$. Prescribe at most one spoke $xt(x)$ for each $x\in X$,
where $t(x)\in T$, and suppose each spoke has a Kempe path.
If $T$ lies in one component of $F_\varphi[\varphi(T)]$, there is a model with separate branch sets that realizes all spokes
and represents some pair of roots of $T$.
\end{lemma}
\begin{proof}
Assign to each $t\in T$ the union of $\{t\}$ and its spoke paths with
their ends in $X$ deleted; keep $X$ as singletons. Since each $x\in X$ has at most one spoke and the
colors are distinct, the branch sets use disjoint sets of colors. A shortest path in
$F_\varphi[\varphi(T)]$ between distinct $T$-branch sets avoids all
other branch sets internally. Absorb its interior into one end
branch set to obtain the additional edge.
\end{proof}

\begin{theorem}[Faithful minors for three roots]\label{three:thm:three}
If $F$ has a proper $r$-coloring making three roots rainbow, where
$r\ge3$, it has an $r$-faithful rooted minor with one branch set per root.
\end{theorem}
\begin{proof}
Let $\Gamma$ join roots $x$ and $y$ when the partition with block $\{x,y\}$
and the third root singleton is not realizable. Every edge of
$\Gamma$ has a Kempe path, since otherwise one Kempe change realizes
that partition. Route $\Gamma$ by Lemma~\ref{lem:three-routing}.
If $\Gamma$ has an edge, every partition permitted by the resulting
model is rainbow or merges a non-edge of $\Gamma$, hence is realizable.

Suppose that $\Gamma$ is empty. If the monochromatic partition is realizable, then singleton branch sets suffice. Otherwise all three
roots lie in one component: if each component contained at most 2,
realizing its pair and permuting colors between components would
make all roots monochromatic. A shortest path between two roots,
minimized over the three pairs, avoids the third internally.
Split it into adjacent branch sets and
keep the third root singleton. The minor excludes the monochromatic
partition, and every other partition it permits is realizable.
\end{proof}

\begin{lemma}[Folding Kempe chains]\label{lem:privatefold}
Let $F$ be properly colored with $m$ colors, and let $R_i$ be an
$(a_i,b_i)$-component for $1\le i\le q$, with all $2q$ colors distinct.
Suppose that no root has color $b_i$ and every root of color $a_i$ lies in
$R_i$. Contract each $R_i$ to $r_i$ of color $a_i$ and delete all
remaining vertices of colors $b_1,\ldots,b_q$. This \emph{folding}
produces a properly $(m-q)$-colored graph $F'$. Every proper coloring of $F'$ with the remaining colors lifts to a proper $m$-coloring of $F$ inducing
the same root partition, with $r_i$ representing the roots in $R_i$.
The colors $b_1,\ldots,b_q$ are the \emph{private colors}.
\end{lemma}
\begin{proof}
No vertex of $R_i$ has a neighbor of color $a_i$ outside $R_i$:
such an edge would be improper or would join the same
$(a_i,b_i)$-component. Thus the stated coloring of $F'$ is proper.
Given a coloring $\eta$ of $F'$, restore every vertex originally of
color $b_i$ to that private color, give the vertices of original color
$a_i$ in $R_i$ color $\eta(r_i)$, and use $\eta$ elsewhere. Edges
without a private-colored end are proper because their distinct
images are adjacent in $F'$. All other edges are proper because each
private color is reserved for its original independent color class.
\end{proof}

\section{\texorpdfstring{The type $(2,2,1,1,1)$}{The type (2,2,1,1,1)}}\label{sec:alpha2}

\begin{lemma}[The type $(2,2,1,1,1)$]\label{alpha:lem:type}
Let $F$ have a proper $7$-coloring $\varphi$, and let $S\subseteq V(F)$
satisfy $|S|=7$ and $\alpha(F[S])=2$. Suppose that the color classes of $\varphi$ on $S$ are
$U,P,\{a\},\{b\},\{c\}$, of sizes $2,2,1,1,1$ and colors $7,1,2,3,4$,
respectively. If $P$ lies in one $(1,5)$-component $X_P$, then $F$ has
a $7$-faithful model with root set $S$.
\end{lemma}
\begin{proof}
For either coloring $\psi$ used below, we construct disjoint connected
sets $X_C$, one for each color class $C$ of $\psi$ on $S$, with
$X_C\cap S=C$ and with $X_P$ as given. Since $\alpha(F[S])=2$, every
vertex of $S$ outside a class of size 2 has a neighbor in it. Thus a partition
permitted by this model can differ from $\pi_\psi(S)$ only by merging
disjoint pairs of singleton classes. It is therefore enough to
make $X_{\{x\}}$ and $X_{\{y\}}$ adjacent whenever $x$ and $y$ are
nonadjacent and Kempe-connected under $\psi$: every permitted merger
is then realized by a Kempe change, and changes for disjoint pairs use
disjoint sets of colors. Hence the model is $7$-faithful.

If $U$ lies in one $(7,6)$-component $X_U$, take $\psi=\varphi$.
Apply Lemma~\ref{lem:three-routing} to the nonadjacent
Kempe-connected pairs among $a,b,c$. Its three branch sets use only
colors $2,3,4$, so together with $X_U$ and $X_P$ they give the required
model.

Otherwise, exchange $7,6$ on one of the two components meeting $U$,
obtaining $\psi$. The five roots $T=S- P$ are now rainbow on
colors $2,3,4,6,7$. Let $D$ be the graph on $T$ consisting of the
nonadjacent Kempe-connected pairs. It is triangle-free, since a
triangle would be an independent set of three vertices in $F[S]$.
Theorem~\ref{route:thm:trianglefree}, applied to the subgraph on these
five colors, supplies the required branch sets, disjoint from $X_P$.
\end{proof}

\section{\texorpdfstring{The type $(3,2,1,1)$}{The type (3,2,1,1)}}\label{sec:palettes}

Throughout this section, $F$ has a proper $7$-coloring $\varphi$, and
$S\subseteq V(F)$ satisfies $|S|=7$ and $\alpha(F[S])=3$. The color
classes of $\varphi$ on $S$ are $U,P,\{a\},\{b\}$, of sizes $3,2,1,1$
and colors $7,1,2,3$, respectively, and for every $f\in\{4,5,6\}$ the
pair $P$ lies in one $(1,f)$-component. Since $U$ is a maximum
independent set of $F[S]$, every vertex of $S- U$ has a
neighbor in $U$. The goal is a $7$-faithful model in $F$ with root
set $S$.

\begin{proposition}[A 3-color component containing $U$]\label{palette:prop:triple}
If $U$ lies in one component $Z$ of $F_\varphi[\{7,c,d\}]$
for distinct $c,d\in\{4,5,6\}$, then $F$ has a $7$-faithful model with
root set $S$.
\end{proposition}
\begin{proof}
Let $g$ be the third color of $\{4,5,6\}$. In
$F_0=F_\varphi[\{1,2,3,g\}]$, fold the $(1,g)$-component containing $P$
to a root $p$. Theorem~\ref{three:thm:three} gives a $3$-faithful model
on $p,a,b$; lift it to $F_0$ and add the branch set $Z$. Since $Z$ is adjacent to all three other branch sets, every partition
permitted by this model has $U$ as a block. Its partition on the three other branch sets is
realized in $F_0$ with the colors $1,2,3,g$, by faithfulness and
Lemma~\ref{lem:privatefold}. Keeping $\varphi$ on the colors $7,c,d$
realizes the whole partition of $S$. Hence the model is $7$-faithful.
\end{proof}

\begin{lemma}[Two roots of weight 2]\label{palette:lem:two-double}
Let $F$ be properly $5$-colored with rainbow roots $p,q,a,b,c$, where
$p$ and $q$ have weight $2$ and $a,b,c$ have weight $1$. If the induced root
graph $L$ satisfies $\alpha_\omega(L)\le3$, then $F$ has a $5$-faithful
model with one branch set for each root.
\end{lemma}
\begin{proof}
Let $D$ be the graph of nonadjacent Kempe-connected root pairs. Every
partition permitted by a model realizing $D$ has blocks independent in
$L\cup D$. Such
blocks have weight at most 3; pairs are realized by independent
Kempe changes, and the only possible triple is $T=\{a,b,c\}$. Also
$pq\in E(L)$. It therefore suffices to route $D$ and either exclude
the triple block $T$ or realize it within its three colors.

If $T$ is not independent in $L$, then $\alpha(L)\le2$, so $D$ is
triangle-free and Theorem~\ref{route:thm:trianglefree} applies.
Otherwise each of $p$ and $q$ has at most one nonneighbor in $T$, by weight.
Hence every component of $D$ has at most one cycle, and
Theorem~\ref{route:cor:unicyclic} suffices unless $D[T]$ is empty and
no recoloring of $F_\varphi[\varphi(T)]$ makes $T$ monochromatic.
In that exceptional case, $T$ lies in one component of this subgraph:
otherwise a Kempe change merging the only pair that may share a
component, followed by color permutations on components, makes $T$
monochromatic. Lemma~\ref{ab:lem:matching}, with centers $T$ and at
most one spoke from each of $p$ and $q$, now realizes $D$ and an edge
inside $T$, excluding the triple block.
\end{proof}

\begin{proposition}[A Kempe chain meeting $U$ twice]\label{palette:prop:pair}
If a $(7,c)$-component contains at least two vertices of $U$ for some
$c\in\{4,5,6\}$, then $F$ has a $7$-faithful model with root set $S$.
\end{proposition}
\begin{proof}
By Proposition~\ref{palette:prop:triple}, we may assume that the
component $R$ contains exactly two vertices of $U$, and that no
component on $7$ and two auxiliary colors contains all of $U$.
Let $u$ be the remaining vertex of $U$, and let $d$ and $g$ be the other auxiliary colors.
The $(7,d)$-component $K$ of $u$ is disjoint from and anticomplete to
$R$, since otherwise $U$ lies in one $\{7,c,d\}$-component.
Exchange $7$ and $d$ on $K$. Now $u$ has color $d$, while $R$ and the
$(1,g)$-component containing $P$ are unchanged.

Fold these two components. The result has five rainbow roots of
weights $2,2,1,1,1$, with weighted independence number at most 3
because $\alpha(F[S])=3$. Lemma~\ref{palette:lem:two-double} gives a
$5$-faithful model. Each partition induced on its five branch sets uses at
most five colors, so Lemma~\ref{lem:privatefold} lifts a realization to
$F$ with seven colors. Hence the lifted model is $7$-faithful.
\end{proof}

The remaining case reduces to the following 6-root theorem, proved
in Appendix~\ref{app:six}. Here $p$ represents the boundary pair $P$,
and the vertices of $U$ have been given distinct colors.

\begin{theorem}[Faithful minors for six weighted roots]\label{six:thm:profile}
Let $H$ have a proper $6$-coloring $\varphi$ with rainbow roots
\[
 R=\{p,a,b,u_0,u_1,u_2\},\qquad U=\{u_0,u_1,u_2\}.
\]
Give $p$ weight $2$ and the other roots weight $1$, and suppose that
\begin{enumerate}
\setlength{\itemsep}{0pt}
\setlength{\parskip}{0pt}
\item the induced root graph $L=H[R]$ satisfies $\alpha_\omega(L)\le3$;
\item $U$ is independent and no two vertices of $U$ are Kempe-connected;
\item $H_\varphi[\varphi(U)]$ has a proper coloring with the $3$ colors
of $\varphi(U)$ in which $U$ is monochromatic.
\end{enumerate}
Under these conditions, $H$ has a $6$-faithful model with one root in each branch set,
except possibly for one merged pair of nonadjacent roots.
\end{theorem}

\begin{lemma}[Splitting a separated monochromatic triple]\label{split:lem:split}
Let $F$ have a proper coloring in which the roots $u_0,u_1,u_2$ have
color $0$, and let $c$ and $d$ be two other colors. If no $(0,c)$- or
$(0,d)$-component contains two roots and no $\{0,c,d\}$-component
contains all three roots, then two reversible Kempe changes within these three
colors make the roots rainbow and pairwise not Kempe-connected.
\end{lemma}
\begin{proof}
Relabel so that $u_0$ lies in a $\{0,c,d\}$-component disjoint from
$u_1$ and $u_2$. Exchange $0$ and $d$ at $u_0$, and exchange $0$ and $c$ at $u_1$. The changes
occur in different 3-color components and give the roots colors
$d,c,0$. Only $u_1$ and $u_2$ can still share a 3-color component;
its $(0,c)$-components are unchanged, so these roots remain
Kempe-disconnected. Repeating the changes reverses them.
\end{proof}

\begin{theorem}[The type $(3,2,1,1)$]\label{split:thm:p3}
In the setting of this section, $F$ has a $7$-faithful model with
root set $S$.
\end{theorem}
\begin{proof}
By Propositions~\ref{palette:prop:triple} and~\ref{palette:prop:pair},
we may assume that no $(7,f)$-component with $f$ auxiliary contains
two vertices of $U$, and no component on $7$ and two auxiliary colors
contains all of $U$. Choose distinct auxiliary colors $c,d,g$.
Lemma~\ref{split:lem:split} makes $U$ rainbow and pairwise
Kempe-disconnected using colors $7,c,d$. Fold the unchanged
$(1,g)$-component containing $P$. The resulting $6$-colored graph
satisfies Theorem~\ref{six:thm:profile}: its weighted independence
number is at most 3 because $\alpha(F[S])=3$, and reversing the two Kempe
changes makes $U$ monochromatic within its three colors.

Lift the model of that theorem to $F$. Every partition induced on its
at most six branch sets is realized with six colors in the folded graph,
and hence with seven colors in $F$ by Lemma~\ref{lem:privatefold}. Hence the model is $7$-faithful.
\end{proof}

\appendix

\section{Proofs of the Kriesell--Mohr theorems}\label{app:routing}

We prove Theorems~\ref{route:cor:unicyclic}
and~\ref{route:thm:trianglefree}. The two contraction lemmas are also
used in Appendix~\ref{app:six}. All roots below have distinct colors.

\begin{lemma}[Suppressing a nonroot]\label{route:lem:suppress}
Let $v$ be a nonroot in a properly colored graph whose only neighbors,
$p$ and $q$, both have color $j$, and contract the path $pvq$ to a
vertex of color $j$. The coloring remains proper, distinct roots remain
distinct, every Kempe path between roots survives, and every model
lifts.
\end{lemma}
\begin{proof}
Only $p$ and $q$ have neighbors outside the contracted set, and neither
has a neighbor of color $j$. At most one is a root. A Kempe path
through $v$ uses color $j$; otherwise the contraction identifies only
its color-$j$ vertices. In either case its image contains a Kempe
path between the same roots. Expand the contracted set to lift a model.
\end{proof}

\emph{Normalization.}
In a counterexample to property~$(\ast)$ minimizing
$|V(F)|+|E(F)|$, select one simple Kempe path per demand. We may
restrict $F$ to the roots and these paths. Each pair of colors occurs
on at most one selected path, and every nonroot lies on at least two
paths: otherwise Lemma~\ref{route:lem:suppress} reduces the
counterexample. This reduction is \emph{normalization}. The same reduction allows additional required edges joining roots, since these have no nonroot ends.

\begin{lemma}[Pendant-color contraction]\label{lem:pendant-colour}
Let $x$ and $y$ be roots of colors $c_x$ and $c_y$ in a properly colored graph $J$,
and let $R$ be a simple Kempe $x,y$-path. Suppose that every nonroot of color $c_x$ lies on $R$ and has only its two path edges in $J$.
Contract $V(R)-\{x\}$ to $y$, retaining color $c_y$.
The resulting graph $J'$ is properly colored, its roots remain
distinct, $xy$ is an edge, and only $x$ has color $c_x$. Moreover:
\begin{enumerate}
\item Kempe paths between roots other than $x$ survive in $J'-x$.
\item Connected subgraphs avoiding $x$ have connected images.
A path between roots other than $x$, avoiding all other roots,
still yields such a path if it avoids color $c_y$ or ends at $y$.
\item Subgraphs using neither $c_x$ nor $c_y$ are unchanged.
If $c_x\notin C$, the image of $J_\varphi[C]$ identifies only vertices
of color $c_y$, and every coloring of that image pulls back with the
same root colors. In particular, inability to make its roots
monochromatic is preserved.
\end{enumerate}
\end{lemma}
\begin{proof}
In $Z=V(R)-\{x\}$, vertices of color $c_x$ have no neighbors
outside $Z\cup\{x\}$, and vertices of color $c_y$ have no neighbors
of color $c_y$. Thus the contraction is proper; moreover, $y$ is the only root in $Z$, and the first edge of $R$ becomes $xy$.

Contraction preserves connectivity. A path avoiding color $c_y$
and with neither end $x$ cannot meet $Z$, because its color-$c_x$
vertices would require neighbors of color $c_y$. A path ending at
$y$ can be truncated at its first visit to the contracted set.
Kempe paths between other roots satisfy one of these alternatives,
proving (1) and (2). Finally, the vertices of $J_\varphi[C]$ identified
in (3) all have color $c_y$, hence are independent; every edge joins distinct images. This observation proves the pullback assertion.
\end{proof}

For applications, retain the named color-induced subgraphs, one Kempe
path per remaining demand, and required edges joining roots. If the
color of a root $x$ occurs in none of the named subgraphs and $x$ has only one demand $xy$, then the lemma applies. After contraction, choose
paths inside the images of the selected paths; (1)--(3) preserve
their required colors and recoloring obstructions, and preserve
root avoidance under the condition in (2).
All contractions are expanded in the final model.

\begin{lemma}[Adding an isolated or pendant root]\label{route:lem:leaf}
If $d_D(x)\le1$ and $D-x$ has property~$(\ast)$, then so does $D$.
\end{lemma}
\begin{proof}
For isolated $x$, delete its color class, route $D-x$, and restore
$x$ as a singleton. Otherwise retain one Kempe path per demand and
apply Lemma~\ref{lem:pendant-colour} to $x$ and its unique demanded
neighbor $y$. Route $D-x$ after deleting $x$, then restore $x$ as
a singleton adjacent to the branch set of $y$ and lift.
\end{proof}

\begin{lemma}[Routing a cycle]\label{route:lem:cycle}
Let $x_0,\ldots,x_{\ell-1}$ be rainbow roots, where $\ell\ge3$,
with a Kempe path for each pair $x_ix_{i+1}$ (indices modulo $\ell$).
There is a model realizing their cycle using only the root colors.
\end{lemma}
\begin{proof}
Restrict to the root colors and take a normalized minimum
counterexample. Let $A_i$ be the color class of $x_i$ and $P_i$
the selected $x_i,x_{i+1}$-path. Every nonroot in $A_i$ belongs
to both $P_{i-1}$ and $P_i$, so $V(P_i)=A_i\cup A_{i+1}$.
An alternating path with differently colored ends uses equal
numbers of its two colors. Hence every $A_i$ has the same size $d$.
For $d=1$ the roots already form the cycle.

For $d\ge2$, let $y_i\in A_i$ be the neighbor of $x_{i-1}$ on
$P_{i-1}$; it is not a root. Delete the old roots. The interior
of $P_i$ still contains $y_i,y_{i+1}$, giving a smaller instance
with roots $y_i$. Route its cycle and add $x_{i-1}$ to the branch
set of $y_i$ along their edge. This cyclic shift gives the required
model on the original roots, a contradiction.
\end{proof}

\begin{proof}[Proof of Theorem~\ref{route:cor:unicyclic}]
Repeatedly remove leaves until each component is a vertex or a
cycle. Apply Lemmas~\ref{route:lem:leaf} and~\ref{route:lem:cycle},
using disjoint root-color sets for different components.
\end{proof}

\begin{lemma}[Routing $K_{2,3}$]\label{route:lem:k23}
If $a,b,x_1,x_2,x_3$ are rainbow roots and every $x_i$ is
Kempe-connected to both $a$ and $b$, then there is a rooted $K_{2,3}$
minor
with parts $\{a,b\}$ and $\{x_1,x_2,x_3\}$, using only their five
colors. The roots $x_1,x_2,x_3$ are the \emph{leaves}.
\end{lemma}
\begin{proof}
Take a normalized minimum counterexample. Let $A$, $B$, and $X_i$ be the color classes of $a$, $b$, and $x_i$, and let $P_{ia}$ and $P_{ib}$ be the selected paths.
Every nonroot of $X_i$ lies on both its paths, and every nonroot
of $A$ or $B$ lies on paths to at least two leaves. No demand is
an edge: otherwise route the remaining unicyclic graph by
Theorem~\ref{route:cor:unicyclic} and restore that edge.
Thus every selected path has length at least 3.

Let $s_i\in A$ be the neighbor of $x_i$ on $P_{ia}$.
Suppose that distinct $i,j,k$ satisfy $s_i,s_k\in V(P_{ja})$.
Keep the leaves singleton and take
\[
 B_a=V(P_{ja})-\{x_j\},\qquad
 B_b=(V(P_{ib})-\{x_i\})\cup
     (V(P_{kb})-\{x_k\}).
\]
These sets are connected and use disjoint colors. The first sees
all three leaves; the second sees $x_i$ and $x_k$, and also $x_j$ because
the neighbor of $x_j$ on $P_{jb}$ lies on $P_{ib}$ or $P_{kb}$.
These five branch sets form the required minor.

Otherwise the sets $J_i=\{j\ne i:s_i\in V(P_{ja})\}$ are
nonempty and pairwise disjoint. Hence $J_i=\{\sigma(i)\}$ for a
3-cycle $\sigma$. The $s_i$ are distinct, since $s_i=s_k$
would force $\sigma(i)=k$ and $\sigma(k)=i$.
On $P_{\sigma(i)a}$, let $y_i\in X_{\sigma(i)}$ be the neighbor
of $s_i$ towards $a$. Delete the six vertices $x_i$ and $s_i$ for $i\in\{1,2,3\}$.
The $y_i,a$-segment survives: the only deleted vertices on
$P_{\sigma(i)a}$ are $x_{\sigma(i)},s_{\sigma(i)},s_i$, all
preceding $y_i$. Also $y_i$ lies on $P_{\sigma(i)b}$, whose
$y_i,b$-segment survives. We have a smaller instance on leaves
$y_1,y_2,y_3$. Route it, then add $s_i$ and $x_i$ to the branch set
of $y_i$ along $x_is_iy_i$. All leaves require the same two
neighbors, so this gives the original model, a contradiction.
\end{proof}

\begin{proof}[Proof of Theorem~\ref{route:thm:trianglefree}]
Route components separately in their root colors. A component
with at most as many edges as vertices is covered by
Theorem~\ref{route:cor:unicyclic}. Any remaining triangle-free
component on at most five vertices must have five vertices and
at least six edges. Degree 4 would leave only four edges,
so some vertex has degree 3. Its neighbors are independent;
all other edges join the fifth vertex to those neighbors.
Thus the component is isomorphic to $K_{2,3}$, which is handled by Lemma~\ref{route:lem:k23}.
\end{proof}

\section{Proof of the 6-root theorem}\label{app:six}

\subsection{Auxiliary rooted-minor lemmas}

We use the following two criteria, neither of which requires a
connectivity assumption on the ambient graph.

\begin{lemma}[Wood--Linusson~{\cite[Lemma~5]{WL}}; see also~{\cite[Lemma~1]{FMW}}]\label{ext:triangle}
For three distinct roots in a graph $F$, either $F$ has a rooted
$K_3$ minor, or some vertex $v$ separates every two roots other than
$v$: each component of $F-v$ contains at most one of them.
\end{lemma}

\begin{lemma}[Fabila-Monroy--Wood~{\cite[Lemma~7]{FMW}}]\label{ext:cycle}
If a cycle contains roots $a,b,c,d$ in this order and there are
disjoint $a,c$- and $b,d$-paths, then there is a $K_4$ minor
rooted at $a,b,c,d$.
\end{lemma}

\begin{lemma}[A 3-color obstruction]\label{core:lem:triangle}
Let $C$ be properly 3-colored with rainbow roots $x_1,x_2,x_3$,
no two Kempe-connected. If no proper 3-coloring makes them
monochromatic, then $C$ has a triangle rooted at them.
\end{lemma}
\begin{proof}
Otherwise choose $v$ from Lemma~\ref{ext:triangle}, labeling the colors
so that $\varphi(v)=\varphi(x_1)=1$. Let $K_i$ be the $(1,i)$-component
of $x_i$, for $i\in\{2,3\}$; both avoid $x_1$. If both avoid $v$, then they lie
in different components of $C-v$, so switching both makes the roots
color 1. Otherwise, by symmetry, we may assume that $v\in K_2$; switch $K_2$. Now $v$ has
color 2, while $x_1$ and $x_2$ have color 1. The new $(1,3)$-component of
$x_3$ avoids $v$ and hence both other roots; switching it makes all
three roots color 1, a contradiction.
\end{proof}

\begin{lemma}[The house configuration]\label{route:lem:house-adaptive}
Let $F$ be a properly 5-colored graph with rainbow roots
$x,y,z,p,q$. If the pairs $xy,xz,yz,xp,pq,qy$ are Kempe-connected,
the pairs $pz,py,xq$ are edges, and $z$ and $q$ are nonadjacent, then
$F$ has a model realizing the six Kempe-connected pairs with all roots
separate or a rooted $K_4$ with root sets $\{x\},\{y\},\{p\},\{z,q\}$.
\end{lemma}
\begin{proof}
Normalize a smallest counterexample as in Appendix~\ref{app:routing},
retaining the three root edges.
Every nonroot lies on at least two selected paths. Consequently the
subgraph $C$ on the colors of $x,y,z$ is the union of their three
selected paths, and the $p,q$-path $S$ contains every vertex of
color $\varphi(p)$ or $\varphi(q)$. By Lemma~\ref{lem:three-routing}, $C$ has a rooted
triangle; extend its branch sets along a spanning forest to partition
$V(C)$ into connected, pairwise adjacent sets $B_x,B_y,B_z$.

Some vertex $s$ of color $\varphi(p)$ on $S$ touches both $B_x$ and
$B_y\cup B_z$: on the $p,x$-path, take the predecessor of its first
vertex of color $\varphi(x)$ in $B_x$. If that predecessor is $p$, use $py$ and $pz$;
otherwise its preceding vertex of color $\varphi(x)$ lies outside $B_x$.
Similarly, follow the $q,y$-path to its first vertex of color $\varphi(y)$
outside $B_x$. Its predecessor $t$, of color $\varphi(q)$, touches both parts,
using $qx$ when $t=q$.

Split $S$ between $s$ and $t$ into connected parts $A\ni p$ and $B\ni q$,
each containing one contact. Both touch $B_x$, and $A$ touches
$B_y$ and $B_z$ through $py$ and $pz$. If $B$ touches $B_y$, then the five sets realize
the prescribed pairs. Otherwise $B$ touches $B_z$, and
$B_x,B_y,A,B_z\cup B$ form the required $K_4$.
\end{proof}

\begin{corollary}[Five roots, one of weight 2]\label{route:cor:weighted-five}
Let $F$ be properly 5-colored with rainbow roots $p,a,b,v,w$, where
$p$ has weight 2 and the other roots have weight 1, and let $D$ be a
graph on the roots whose edges are nonadjacent Kempe-connected pairs
other than $vw$. If the root graph $L$ satisfies $\alpha_\omega(L)\le3$
and $vw\notin E(L)$, then $F$ has a model realizing $D$ in which all
roots are separate or only $v$ and $w$ are merged.
\end{corollary}
\begin{proof}
If $D$ is triangle-free, apply
Theorem~\ref{route:thm:trianglefree}. Otherwise its triangle avoids
$p$ and cannot contain $v$ and $w$; say it is $T=\{a,b,v\}$.
Weight bounds $p$ to one $D$-neighbor in $T$. The root $w$ also has at
most one: $wv$ is excluded, and $wa,wb\in E(D)$ would make
$T\cup\{w\}$ independent. Thus the remaining demands are among
$px,wy,pw$. If any is absent, apply
Theorem~\ref{route:cor:unicyclic}.

Otherwise $y\ne v$; weight excludes $x=v$ and $x=y$.
After exchanging $a$ and $b$, the demands are $ab,av,bv,ap,pw,wb$.
Weight forces $pb,pv\in E(L)$, and independence forces $aw\in E(L)$.
Apply Lemma~\ref{route:lem:house-adaptive} with
$(x,y,z,p,q)=(a,b,v,p,w)$.
\end{proof}

\begin{lemma}[A rooted 2-edge path]\label{route:lem:star}
An $s,x$-path avoiding $y$ and an $s,y$-path avoiding $x$
contain a model of the path $xsy$.
\end{lemma}
\begin{proof}
In their union, take a minimal tree containing $s,x,y$. The vertex
$x$ is an end of the first path and does not lie on the second, so it
has degree 1 in the union; hence $x$, and likewise $y$, is a leaf. Let $z$ be the first common vertex
of the $x,s$- and $y,s$-paths (possibly $z=s$). Use the
$z,s$-path as the branch set at $s$ and the $x,z$- and $y,z$-paths, with $z$ removed, as the other 2.
\end{proof}

\begin{lemma}[Merging two roots of a triangle]\label{adaptive:lem:bag}
If $H$ has a triangle rooted at $x,y,z$, then one component of $H-z$
contains $x$ and $y$ and is adjacent to $z$.
\end{lemma}
\begin{proof}
The branch sets at $x$ and $y$ are connected by an edge and avoid $z$.
A path through the third branch set from $z$ to either of them
establishes the last assertion.
\end{proof}

\begin{lemma}[A matching and two linkages]\label{same:lem:matching}
Let $a,b,c,d$ be distinct vertices such that $ab$ and $cd$ are edges.
If there are disjoint $a,c$- and $b,d$-paths, and also disjoint $a,d$-
and $b,c$-paths, then there is a $K_4$ minor rooted at $a,b,c,d$.
\end{lemma}
\begin{proof}
The first linkage, together with the edges $ab$ and $cd$, gives a cycle in the order $a,b,d,c$;
the second joins opposite roots. Apply Lemma~\ref{ext:cycle}.
\end{proof}

\subsection{Root partitions and obstructions}

Assume the hypotheses of Theorem~\ref{six:thm:profile}, with coloring
$\varphi$, root set $R=\{p,a,b,u_0,u_1,u_2\}$, root graph $L=H[R]$,
and $U=\{u_0,u_1,u_2\}$. Let $D$ be the graph on $R$ whose edges, the \emph{demands}, are the
nonadjacent Kempe-connected pairs of roots; by hypothesis~2, $D[U]$ has
no edges. A \emph{$U$-pair} is a 2-element subset of $U$.
For $T\subseteq R$, put $C_T=H_\varphi[\varphi(T)]$.

A triple $T\ne U$ independent in $L\cup D$ is \emph{obstructed} if no
proper coloring of $C_T$ within its three colors makes $T$
monochromatic. Lemma~\ref{core:lem:triangle} gives a triangle rooted
at every obstructed triple. A model \emph{hits} a triple when two of its roots lie in distinct adjacent branch sets. It is
\emph{admissible} if it represents $L\cup D$, hits every obstructed
triple, and has one root per branch set except possibly one pair
independent in $L\cup D$.

\begin{lemma}[Realizing root partitions]\label{count:lem:profile}
Every partition of $R$ into independent sets of $L\cup D$, with no
obstructed triple as a block, is realized by a proper 6-coloring of
$H$. Hence every admissible model is $6$-faithful.
\end{lemma}
\begin{proof}
Each block has weight at most 3. A 2-root block is made
monochromatic by a Kempe change, since its roots are not
Kempe-connected. A 3-root block is handled by the hypothesis for
$U$, or by its being unobstructed. Each operation uses only its
block's original colors, so the operations commute and different
blocks retain distinct colors. A coloring of an admissible minor
induces precisely such a partition.
\end{proof}

\begin{lemma}[Independent triples and demand counts]\label{count:lem:triples}\label{count:lem:demands}
Apart from $U$, the independent triples of $L$ have the forms
\[
T_a=\{a,u_i,u_j\},\qquad T_b=\{b,u_i,u_j\},\qquad
T_{ab}=\{a,b,u_i\}.
\]
There is at most one of each type, and they share a member of $U$.
If $T_a$ is independent in $L\cup D$, its outside roots $p,b,u_k$ have
at most $1,2,0$ demands into it and at most two demands among
themselves; thus $|E(D)|\le5$. For $T_{ab}$, each outside root has at
most one demand into it, and at most one demand joins outside roots;
thus $|E(D)|\le4$.
\end{lemma}
\begin{proof}
A triple containing $p$ has weight 4. Each of $a$ and $b$ has a neighbor in
$U$, and if $ab\notin E(L)$, they have at most one common nonneighbor
in $U$; otherwise there is an independent set of size 4. These facts prove the classification and the uniqueness. The two $U$-pairs intersect,
and the common nonneighbor of $a$ and $b$ in $U$ belongs to every
existing $U$-pair. These facts prove the intersection assertion.

The nonneighbors of $p$ form a clique in $L$, since two nonadjacent
ones together with $p$ have weight 4. This bounds its demands into
any independent triple by one. For $T_a$, the root $b$ cannot miss
all three roots, $au_k$ is an edge, and $\{p,b,u_k\}$ contains an edge.
For $T_{ab}$, each remaining $u_j$ has a neighbor in $\{a,b\}$, while
$p$ misses at most one vertex of $U$. These give the claimed counts.
\end{proof}

In the constructions below, retain all root edges and keep unused
roots as singleton branch sets. After removing a root by
Lemma~\ref{lem:pendant-colour}, restore it adjacent to its demanded
neighbor and lift the contractions. We specify why each required
path or 3-color subgraph survives. To prove admissibility, it
then suffices to check demands, hits, and the independence of any
merged pair.

\begin{lemma}[No obstructed triple]\label{lem:noobstruction}
If no triple is obstructed, there is an admissible model with all
roots separate or one pair from $U$ merged.
\end{lemma}
\begin{proof}
The roots $p,a,b$ have at most $1,2,2$ demands into $U$, respectively.
Choose $u\in U$ of demand degree at most one and put
$\{v,w\}=U-\{u\}$. If $u$ is isolated, delete its color class.
Otherwise apply Lemma~\ref{lem:pendant-colour} to its unique demand
$ud$ and delete $u$. The resulting 5-colored graph retains
$L-u$ and the demands of $D-u$; new edges are incident with $d$, so
$vw$ remains absent. Apply Corollary~\ref{route:cor:weighted-five} to
those demands still nonadjacent, then restore $u$ and lift. The only possible merged pair is $\{v,w\}$, which is independent in $L\cup D$.
\end{proof}

\subsection{One obstructed triple}

\begin{proposition}[An obstructed $T_{ab}$]\label{ab:prop:ab}
If $T=\{a,b,u_0\}$ is obstructed, there is a model with all roots
separate that represents $L\cup D$ and hits $T$.
\end{proposition}
\begin{proof}
The graph $C=C_T$ contains a rooted triangle and hence an $a,b$-path avoiding $u_0$. Each outside root has at most one demand into
$T$, and the only possible outside demand is, after relabeling,
$pu_1$. Without it, apply Lemma~\ref{ab:lem:matching}.
Suppose that $pu_1\in E(D)$.

If $p$ or $u_1$ has no demand into $T$, remove that pendant root;
its two colors avoid $C$. Apply Lemma~\ref{ab:lem:matching} to the
remaining spokes and restore it.

If their demands both end at $t\in T$, use
Lemma~\ref{lem:three-routing} on $t,p,u_1$, with the branch sets at
$p$ and $u_1$ confined to their two colors. Absorb the possible spoke from
$u_2$, minus $u_2$, into its endpoint's branch set. The connected
component of $C$ meeting $T$ avoids the outside branch sets, so a
shortest path between two $T$-branch sets creates a hit.

Otherwise weight forces $pu_0\in E(L)$, and the demands may be
labeled $pa$ and $u_1b$. Weight and independence force $pb,u_1a\in E(L)$.
Choose an $a,b$-path $Q\subseteq C$ avoiding $u_0$.
Remove $u_2$ if it has a demand; the path $Q$ survives since that demand ends
at $a$ or $b$. The disjoint Kempe $a,p$- and $u_1,b$-paths,
together with $au_1$ and $bp$, give a cycle in the order $a,u_1,b,p$.
Its opposite roots are linked by the disjoint path $Q$ and Kempe $p,u_1$-path. Lemma~\ref{ext:cycle} gives a rooted $K_4$ avoiding
$u_0$, representing the three demands and hitting $T$ through $ab$.
\end{proof}

\begin{lemma}[A triangle with one merged pair]\label{single:lem:merge}
Let $b,t,x,y$ be vertices of distinct colors in a properly colored
graph $J$. Suppose that $\{t,x,y\}$ is independent, $bt$ is an edge,
and $b$ is Kempe-connected to both $x$ and $y$. If $t,x,y$ lie in one
component of the graph obtained by deleting the color class of $b$,
then $J$ has three pairwise adjacent branch sets with root sets
$\{b\},\{t,x\},\{y\}$ or $\{b\},\{t,y\},\{x\}$.
\end{lemma}
\begin{proof}
By Menger's Theorem, there are two disjoint paths from $\{b,t\}$ to
$\{x,y\}$: a one-vertex separator would meet both Kempe paths from
$b$, hence have the color of $b$, contradicting the color-avoiding
path from $t$ to $x$. Relabel so these paths are $Q:t\to x$ and
$R:b\to y$. A $t,y$-path avoiding the color of $b$ supplies a
$Q,R$-subpath ending at $z\ne b$, internally disjoint from both.
Add its interior to $Q$ and split $R$ just before $z$.
The three sets are pairwise adjacent, using $bt$ and the two split
edges.
\end{proof}

\begin{proposition}[A unique obstructed $T_a$]\label{single:prop:single}
If $T=\{a,u_0,u_1\}$ is the only obstructed triple, there is an
admissible model merging exactly two roots of $T$.
\end{proposition}
\begin{proof}
Put $C=C_T$. The outside roots $p,b,u_2$ have at most $1,2,0$
demands into $T$, respectively. Route their internal demands by
Lemma~\ref{lem:three-routing}, with $b$ distinguished. The branch
sets $B_p,B_{u_2}$ use only their two colors and all three avoid $C$.
For each demand from $b$ to $T$, truncate its Kempe path at its first
vertex of $B_b$. Contract $B_b$ to $b$, retaining $C$, these paths,
and the root edges from $b$ to $T$. The resulting graph is properly 4-colored.

Let $t$ be the demanded neighbor of $p$ in $T$, or any root of $T$
if there is none, and let $Q=N_D(b)\cap T$.
If $|Q\cup\{t\}|\le2$, choose a pair $M\subseteq T$ containing
$Q\cup\{t\}$ and write $T-M=\{z\}$. By
Lemma~\ref{adaptive:lem:bag}, a component $A$ of $C-z$ contains $M$
and touches $z$. When $Q\ne\varnothing$, add a spoke from $b$ to
$Q$, minus $b$, to $A$; this represents every demand from $b$ into
$T$. If $|Q\cup\{t\}|=3$, then $Q=T-\{t\}$. Since $b$ has a
neighbor in $T$, $bt$
is an edge, and Lemma~\ref{single:lem:merge} gives a triangle with
one pair of $T$ containing $t$ merged.

Expand $B_b$ and restore $B_p,B_{u_2}$. Any demand $pt$ is
represented by the edge from $p$ to the other root merged with $t$,
since $p$ has at most one nonneighbor in $T$. The merged pair is
independent in $L\cup D$, and $T$ is hit.
\end{proof}

\subsection{Several obstructed triples}

\begin{lemma}[Demand structure]\label{small:lem:shape}
For at least two obstructed triples, the following list is exhaustive
up to exchanging $a$ with $b$ and relabeling $U$.
\begin{enumerate}
\item $T_a=\{a,u_0,u_1\}$, $T_b=\{b,u_0,u_1\}$:
$ab,au_2,bu_2\in E(L)$; every demand contains $p$, and $d_D(p)\le3$.
\item $T_a=\{a,u_0,u_1\}$, $T_b=\{b,u_0,u_2\}$:
$au_2,bu_1\in E(L)$; only $ab$ can be demanded away from $p$, and
$d_D(p)\le2$. If $T_{ab}$ is obstructed, then $ab\notin E(D)$.
\item $T_a=\{a,u_0,u_1\}$, $T_{ab}=\{a,b,u_0\}$, but not $T_b$:
$au_2,bu_1\in E(L)$, and only $bu_2$ can be demanded away from $p$.
\end{enumerate}
\end{lemma}
\begin{proof}
The classification follows from Lemma~\ref{count:lem:triples}.
Each of $a$ and $b$ has a neighbor in $U$, and no independent 4-set
exists, forcing the listed edges. Every other pair away from $p$
lies in $U$ or an obstructed triple, except the listed possibilities.
Finally, the nonneighbors of $p$ form a clique: in case 1 every clique of order at least 2 in $L-p$ lies in $\{a,b,u_2\}$, and in case 2, $L-p$ consists
of $au_2$ and $bu_1$ and possibly $ab$.
\end{proof}

\begin{proposition}[At most one demand]\label{small:prop:small}
If at least two triples are obstructed and $|E(D)|\le1$, there is an
admissible model with all roots separate.
\end{proposition}
\begin{proof}
When $E(D)=\{pw\}$, first remove $p$ by
Lemma~\ref{lem:pendant-colour}. A path in $C_T$ survives if it avoids
the color of $w$ or ends at $w$.

\emph{Different $U$-pairs (case 2).} Choose
$Q_a:u_0\to a$ in $C_{T_a}-u_1$ and
$Q_b:u_0\to b$ in $C_{T_b}-u_2$.
If $E(D)=\varnothing$ or $E(D)=\{pw\}$ with $w\in\{a,b,u_0\}$, both
survive, and Lemma~\ref{route:lem:star} gives $u_0a$ and $u_0b$.
If $E(D)=\{ab\}$, the proof of Lemma~\ref{lem:three-routing} applies to $Q_a$, $Q_b$, and a Kempe $a,b$-path: their contacts with that path
have colors $\varphi(a),\varphi(b)$, respectively. The result is a rooted triangle.
If $E(D)=\{pu_2\}$, use $Q_a$ and $R_b:b\to u_2$ in
$C_{T_b}-u_0$, both of which survive. If they are disjoint, split them to give
$u_0a$ and $bu_2$. Otherwise let $v$ be the first contact of $R_b$ with
$Q_a$ from $b$. Since their common vertices have color $\varphi(u_0)$, the
$u_0,v$-segment of $Q_a$, its remainder, and the segment of $R_b$ preceding $v$
give a model of $au_0b$. The case $pu_1$ is symmetric.
These edges hit $T_a$, $T_b$, and also $T_{ab}$ if obstructed.

\emph{The same $U$-pair (case 1).} Put $s=w$ if
$E(D)=\{pw\}$ with $w\in\{u_0,u_1\}$, and $s=u_0$ otherwise.
The paths from $s$ to $a$ and $b$ in their triple graphs, avoiding the other
member of $\{u_0,u_1\}$, survive and give $sa$ and $sb$ by
Lemma~\ref{route:lem:star}. These edges hit both triples, and the triple $T_{ab}$ is not independent.

\emph{The triples $T_a$ and $T_{ab}$ (case 3).} It suffices to realize
$au_0$. Both triple graphs contain such a path avoiding their third
root. For $E(D)=\{pw\}$, use the $T_{ab}$ path if $w=u_1$ and the
$T_a$ path otherwise. For $E(D)=\{bu_2\}$, remove $u_2$; both colors
of this demand avoid $C_{T_a}$, so use its path.
\end{proof}

\begin{proposition}[The same $U$-pair]\label{same:prop:same}
If $T_a=\{a,u_0,u_1\}$ and $T_b=\{b,u_0,u_1\}$ are obstructed,
there is an admissible model with all roots separate.
\end{proposition}
\begin{proof}
By Proposition~\ref{small:prop:small}, we may assume that $|E(D)|\ge2$.
The demanded neighbors of $p$ form a clique, hence lie in
$\{a,b,u_2\}$; also $pu_0,pu_1\in E(L)$.
If $pu_2\in E(D)$, remove $u_2$; its two colors avoid both triple
graphs. Choose paths $Q_a:u_0\to a$ and $Q_b:u_0\to b$ in those
graphs, both avoiding $u_1$.

If at most one of $pa$ and $pb$ is demanded, remove $p$ along that demand if present; the paths $Q_a$ and $Q_b$ survive because one ends at its neighbor and
the other avoids that neighbor's color. Now Lemma~\ref{route:lem:star} gives $u_0a$ and $u_0b$.
If both are demanded, each of $Q_a$ and $Q_b$ is disjoint from the opposite
Kempe path from $p$, by colors. Together with $ab$ and $pu_0$,
Lemma~\ref{same:lem:matching} gives a rooted $K_4$ avoiding $u_1$ and $u_2$.
Both constructions hit the two triples.
\end{proof}

\begin{proposition}[Different $U$-pairs, demands at $p$]\label{star:prop:different}
If $T_a=\{a,u_0,u_1\}$ and $T_b=\{b,u_0,u_2\}$ are obstructed
and every demand contains $p$, there is an admissible model with all
roots separate.
\end{proposition}
\begin{proof}
Only two demands remain to consider. Their ends $x$ and $y$ are adjacent,
so, up to symmetry, $\{x,y\}=\{a,b\}$ or $\{a,u_2\}$; also
$pu_0\in E(L)$. Use the paths in the following table.
\[
\begin{array}{c|cc}
\{x,y\}&Q_x:u_0\to x&Q_y:u_0\to y\\\hline
\{a,b\}&C_{T_a}-u_1&C_{T_b}-u_2\\
\{a,u_2\}&C_{T_a}-u_1&C_{T_b}-b
\end{array}
\]
Each exists by the rooted triangle and avoids all other roots.
Each is disjoint from the opposite Kempe path from $p$, by colors.
Lemma~\ref{same:lem:matching}, with matching $xy$ and $pu_0$, gives a
rooted $K_4$. Its edges $u_0x$ and $u_0y$ hit both triples, and $u_0a$
(or symmetrically $u_0b$) hits $T_{ab}$ when obstructed.
\end{proof}

\begin{proposition}[The triples $T_a$ and $T_{ab}$, demands at $p$]\label{star:prop:ab}
Suppose that $T_a=\{a,u_0,u_1\}$ and $T_{ab}=\{a,b,u_0\}$ are
obstructed but $T_b$ is not. If every demand contains $p$, or
$E(D)=\{pb,pu_1,bu_2\}$, then there is an admissible model with all roots
separate.
\end{proposition}
\begin{proof}
By Proposition~\ref{small:prop:small}, we may assume that $p$ has two demands.
Their ends form a clique in $L-p$, so are $\{b,u_1\}$,
$\{a,u_2\}$, or $\{b,u_2\}$; also $pu_0\in E(L)$.

For $\{b,u_1\}$, take $u_0,b$- and $u_0,u_1$-paths in
$C_{T_{ab}}-a$ and $C_{T_a}-a$. Each avoids the opposite Kempe path
from $p$, by colors. Lemma~\ref{same:lem:matching}, with matching
$bu_1$ and $pu_0$, gives a rooted $K_4$ whose edges $u_0b$ and $u_0u_1$ hit
both triples. If $bu_2$ is also demanded, first remove $u_2$:
the first path ends at $b$, the second avoids its color, and both
Kempe paths at $p$ survive.

For $\{a,u_2\}$, Lemma~\ref{lem:three-routing} gives a triangle
on $a,p,u_2$ with the last two branch sets confined to their colors.
A $u_0,a$-path in $C_{T_a}-u_1$ meets this model first in the
$a$-branch set; its preceding segment gives the $u_0$-branch set.
For $\{b,u_2\}$, a triangle on $b,p,u_2$ and an $a,u_0$-path
in $C_{T_a}-u_1$ use disjoint colors. In both cases $au_0$ hits both
triples.
\end{proof}

\begin{proposition}[Different $U$-pairs, with demand $ab$]\label{adaptive:prop:diff}
If $T_a=\{a,u_0,u_1\}$ and $T_b=\{b,u_0,u_2\}$ are obstructed,
$ab\in E(D)$, and $p$ has a demand, then there is an admissible model
with one merged pair.
\end{proposition}
\begin{proof}
The graph $L-p$ is the matching with edges $au_2$ and $bu_1$.
If $p$ has a demand into $\{a,u_0,u_2\}$, its nonneighbors lie in
$\{a,u_2\}$ or equal $\{u_0\}$. Thus $pb$, $pu_1$, and at least one of $pa$ and $pu_0$ are edges. By Lemma~\ref{adaptive:lem:bag}, a component
of $C_{T_a}-u_1$ contains $a$ and $u_0$ and touches $u_1$.
Add a Kempe $a,b$-path minus $b$ to obtain $A$.
It touches $b$ and $u_1$, touches $u_2$ through $au_2$, and touches $p$
through $pa$ or $pu_0$. A possible demand $pu_2$ is routed in its
two colors, disjoint from $A$.
Hence all demands are represented, the independent pair $\{a,u_0\}$ is merged, and both triples are hit. Otherwise all demands at $p$ end
in $\{b,u_1\}$, and the symmetric construction merges $b$ and $u_0$.
\end{proof}

\begin{proposition}[The triples $T_a$ and $T_{ab}$, with demand $bu_2$]\label{adaptive:prop:ab}
Suppose that $T_a=\{a,u_0,u_1\}$ and $T_{ab}=\{a,b,u_0\}$ are
obstructed but $T_b$ is not. If $bu_2\in E(D)$ and $p$ has a demand,
then there is an admissible model.
\end{proposition}
\begin{proof}
Now $L-p$ is the matching with edges $au_2$ and $bu_1$. If $p$ has two demands, then their ends are $\{a,u_2\}$ or $\{b,u_1\}$; the latter case is
Proposition~\ref{star:prop:ab}.

Suppose $pu_0\notin E(D)$. Lemma~\ref{adaptive:lem:bag} gives a
component $A$ of $C_{T_{ab}}-u_0$ containing $a$ and $b$ and touching $u_0$.
It touches $u_1$ and $u_2$ through $bu_1$ and $au_2$, and $p$ through $pa$ or
$pb$, since $p$ cannot miss both $a$ and $b$. Thus it represents demands
$pa,pb,bu_2$. Any remaining demand $pu_i$ is routed in its two
colors, disjoint from $A$. The merged pair $\{a,b\}$ is independent in
$L\cup D$, and both triples are hit.

It remains that $E(D)=\{pu_0,bu_2\}$. Remove $p$ along its demand.
By Lemma~\ref{lem:pendant-colour}(3), neither triple becomes
monochromatically colorable in its 3-color graph, and neither $\{a,b\}$ nor $\{a,u_1\}$ becomes Kempe-connected, because their colors are untouched.
The root $p$ is adjacent in $L$ to every other root except $u_0$,
so restoring it represents all its required adjacencies.
\begin{itemize}
\item If $a$ and $u_0$ are now Kempe-connected, route that pair and $bu_2$
in disjoint colors; the edge $au_0$ hits both triples.
\item If $u_0$ is Kempe-connected to neither $a$ nor $b$,
Lemma~\ref{core:lem:triangle} still applies to $T_{ab}$. The
construction of $A$ above merges $a$ and $b$ and represents $bu_2$ by
$au_2$.
\item If $u_0$ is Kempe-connected to both $b$ and $u_1$, route the path
$u_2bu_0u_1$ by Theorem~\ref{route:cor:unicyclic} in its four colors; the pairs $bu_0$ and $u_0u_1$ hit the two triples.
\item Otherwise $u_0$ is Kempe-connected to $b$ but to neither $a$ nor $u_1$. Lemma~\ref{core:lem:triangle} again gives a triangle rooted at
$T_a$. Remove $u_2$
along $bu_2$, whose colors avoid $C_{T_a}$, and use
Lemma~\ref{ab:lem:matching} to realize $bu_0$ and an edge within
$T_a$.
\end{itemize}
Restore the removed roots and lift. Each construction represents the
demands and hits both triples, with at most one independent merger.
\end{proof}

\subsection{Completion of the proof}

\begin{proof}[Proof of Theorem~\ref{six:thm:profile}]
By Lemma~\ref{count:lem:profile}, it suffices to construct an
admissible model. Lemma~\ref{lem:noobstruction} handles no obstructed
triple; Propositions~\ref{ab:prop:ab} and~\ref{single:prop:single}
handle one; and Proposition~\ref{small:prop:small} handles at least two with $|E(D)|\le1$. Otherwise Lemma~\ref{small:lem:shape} gives
the cases below, up to exchanging $a$ and $b$. The different-$U$-pair
case includes all three triples being obstructed.
\[
\begin{array}{l|l|l}
\text{Obstructed triples}&\text{Demand away from }p&\text{Proposition}\\\hline
T_a,T_b\text{, same }U\text{-pair}&\text{none}&\ref{same:prop:same}\\
T_a,T_b\text{, different }U\text{-pairs}&ab\notin E(D)&\ref{star:prop:different}\\
&ab\in E(D)&\ref{adaptive:prop:diff}\\
T_a,T_{ab}\text{, but not }T_b&bu_2\notin E(D)&\ref{star:prop:ab}\\
&bu_2\in E(D)&\ref{adaptive:prop:ab}
\end{array}
\qedhere
\]
\end{proof}

\section*{Acknowledgements}
OpenAI's AI systems, accessed through Codex in the OpenAI research
workspace, were used during the development and preparation of this
manuscript. The author's scientific contributions are in Section 2. Claude Opus 5.5 was also used to revise the article. 
We acknowledge OpenAI for providing these tools and the research
workspace. The manuscript's authors retain responsibility for all
mathematical claims and the final text.

\end{document}